\documentclass{amsart}

\usepackage{amsmath,amssymb,amsfonts,amscd}
\usepackage[all,cmtip]{xy}
\usepackage{enumerate}
\usepackage{ amssymb, latexsym, amsmath}

\usepackage{lingmacros}
\usepackage{tree-dvips}
\usepackage{amssymb,amsfonts,amsthm,amsmath}

\usepackage{mathrsfs}
\usepackage[english]{babel}
\usepackage[all,cmtip]{xy}
\usepackage{tikz}
\usepackage{tikz-cd}
\usetikzlibrary{cd,quotes}
\usetikzlibrary{calc,babel}
\usepackage{mathtools}

\usepackage{tensor}
\usepackage{csquotes}
\usepackage[breaklinks]{hyperref}
\usetikzlibrary{arrows,chains,matrix,positioning,scopes}

\usepackage{fullpage}
\usepackage{url}
\usepackage{hyperref}
\usepackage{ marvosym }
\usepackage{amssymb}

\numberwithin{equation}{section}

\theoremstyle{plain}
\newtheorem{theorem}{Theorem}[section]

\newtheorem{prop}[theorem]{Proposition}
\newtheorem{lemma}[theorem]{Lemma}

\theoremstyle{definition}
\newtheorem{defn}[theorem]{Definition}

\newtheorem{rmk}[theorem]{Remark}

\newcommand{\R}{\mathbb{R}}

\newcommand{\C}{\mathbb{C}}
\newcommand{\Z}{\mathbb{Z}}

\theoremstyle{remark}
\newtheorem{remark}[theorem]{Remark}

\makeatletter

\newcommand{\Rmnum}[1]{\expandafter\@slowromancap\romannumeral #1@}
\makeatother
\newcommand{\Aut}{\operatorname{Aut}}

\newcommand{\Id}{\operatorname{Id}}

\newcommand{\Q}{\mathbb{Q}}

\newcommand{\M}{\overline{\mathcal{M}}}
\renewcommand{\P}{\mathbb{P}}

\usepackage[margin=0.9in]{geometry}

\title{On the Non-triviality of the FOP Poincar\'e Pairing}
\author{mohamad rabah }
\date{December 2026}

\begin{document}
\begin{abstract}
    We express the FOP Poincar\'e pairing introduced in \cite{BaiXu2026}, in terms of the classical intersection pairing and the FOP Seidel operator associated to the constant Hamiltonian loop. By an explicit computation, we show that the FOP Poincar\'e pairing can differ from the classical intersection pairing, even after extending our coefficients to the rationals. From this, it follows that the PSS and SSP maps as constructed in \cite{BPX24} and \cite{BaiXu2026}, are not inverses to each others. In return, it follows that the FOP Seidel operator does not define a representation of the fundamental group of the group of Hamiltonian diffeomorphisms. More generally, it follows that the FOP Euler class of a normally complex derived orbifold chart does not satisfy the $S^1$-localization property. 
\end{abstract}
\maketitle

\section{Introduction}
Let $(X,\omega)$ be a closed symplectic manifold and let $\Lambda$ be its full integral Novikov ring over the group
\[
\Pi:=\pi_2(X)/(\ker(\omega)\cap\ker(c_1(TX))),
\]
as given in Equation $1.2$ of \cite{BaiXu2026}. In \cite{BaiXu2026}, the authors define a bilinear pairing (c.f. Theorem $D$ of \cite{BaiXu2026})
\[
\langle .,.\rangle_\text{FOP}:H_*(X;\Lambda)\widehat{\otimes}_\Lambda H_*(X;\Lambda)\rightarrow \Lambda, 
\]
called the FOP Poincar\'e pairing (c.f. Definition $1.3$ of \cite{BaiXu2026}).
Such pairing is given using a choice of Hamiltonian on $X$, nevertheless by compatibility and continuation arguments (c.f. Theorem $D$ and Theorem $E$ of \cite{BaiXu2026}), such pairing is independent of the choice of Hamiltonian or the auxiliary data needed to define it. The authors then ask if the FOP Poincar\'e pairing agrees with the classical intersection pairing on $X$ extended over $\Lambda$.

In this note, we express the FOP Poincar\'e pairing in terms of the $\textit{counts}$ of parametrized genus-zero pseudo-holomorphic curves with two-marked points and the classical intersection pairing. We also show that the FOP Poincar\'e pairing actually differs from the standard intersection pairing by giving an example. To be more precise, we prove the following:

\begin{theorem}\label{mainThmI}
    For $a,b\in H_*(X;\Lambda)$ the FOP Poincar\'e pairing can be expressed by
    \begin{equation}\label{deformedEqu}
        \langle a, b\rangle_\text{FOP}=\langle S_0(e)a,b\rangle_\text{classical},
    \end{equation}
    where $S_0(e)$ is the FOP Seidel operator of the trivial Hamiltonian fibration $S^2\times X\rightarrow S^2$, with the constant section as a reference class.
\end{theorem}

\begin{remark}
    To explain the notation in Theorem \ref{mainThmI}, $e$ denotes the unit in $\pi_1(\mathrm{Ham}(X,\omega))$, while $0$ denotes the constant section.
\end{remark}

For instance, if we fix $\{e_i\}$ any homogeneous basis of $H_*(X;\Z)/\mathrm{Tor}$ and consider the coefficient matrix $(g_{ij}:=\langle e_i,e_j\rangle_\text{classical})$ of the classical intersection pairing, and using Corollary $1.4$ of \cite{BaiXu2026} or Theorem $3.8$ of \cite{BPX24} we write $S_0(e)=\Id+\sum_{\omega(A)>0}q^A S_A$ then, the FOP Poincar\'e pairing has a matrix representation
\[
 g^\text{FOP}_{ij}=g_{ij}+\sum_{\omega(A)>0}q^A\langle S_Ae_i,e_j\rangle_\text{classical},
\]
with respect to the basis $\{e_i\}$. It should be noted that over the rationals, the Seidel operator $S_0^\Q(e)$ given by the trivial Hamiltonian fibration with the constant section as a reference class, as constructed in \cite{Seidel1997} and more generally in \cite{McDuff2000}, acts by the identity on $H_*(X;\Lambda)$. Nevertheless, we show in Section \ref{ExampleSection} that over the integers, such operator is non-trivial in general. In particular, if we denote by $\Lambda^\Q$ the rational Novikov field over $\Pi$, then we have 
\[
S_0(e)\widehat{\otimes}_\Lambda\Lambda^\Q\neq S_0^\Q(e).
\]
Moreover, it follows that the PSS and SSP maps in \cite{BPX24} and \cite{BaiXu2026} are not inverses to each others in general (c.f. Remark $1.1$ of \cite{BaiXu2026}). Indeed, if we denote by $\Phi^\text{PSS}_H$ and $\Phi^\text{SSP}_H$, the PSS and SSP maps given by a non-degenerate time-dependent $1$-periodic Hamiltonian $H$ on $X$, then
\[
\Phi^\text{SSP}_H\circ\Phi^\text{PSS}_H=S_0(e)\neq \Id,
\]
in general.

Another thing worth noting, is that the FOP Seidel operator fails to define a representation of $\pi_1(\mathrm{Ham}(X,\omega))$ in general (c.f. Section $3.2$ of \cite{BPX24}). Indeed, if so, then $S_0(e)^2=S_0(e)$ and as $S_0(e)$ is invertible, it follows that $S_0(e)=\Id$, contradicting Section \ref{ExampleSection}. Nevertheless, if for $\phi\in\pi_1(\mathrm{Ham}(X,\omega))$ we define a $\textit{corrected}$ Seidel operator by
\[
\hat{S}(\phi):=S_0(e)^{-1}\circ S_0(\phi),
\]
where $S_0(\phi)$ is given by Proposition $3.12$ of \cite{BPX24}, then 
\[
\phi\in\pi_1(\mathrm{Ham}(X,\omega))\mapsto \hat S(\phi)
\]
defines a representation of $\pi_1(\mathrm{Ham}(X,\omega))$. Finally, we note that in general, the FOP Euler class of a normally complex derived orbifold chart does not satisfy the $S^1$-localization property, as otherwise we will have $S_0(e)=\Id$, contradicting Section \ref{ExampleSection}.

The key idea of this note is to interpret the FOP Poincar\'e pairing in terms of the moduli space of pseudo-holomorphic sections of the trivial Hamiltonian fibration. To be more precise, we identify the count defining the left hand side of Equation \ref{deformedEqu} with a count of genus-zero stable pseudo-holomorphic sections of the trivial Hamiltonian fibration
\[
S^2\times X\rightarrow S^2,
\]
with two marked points projecting to $0$ and $\infty$. From this perspective, the parametrized component of the domain of the curves used in the count of the left hand side of Equation \ref{deformedEqu} is identified with the $\textit{stem}$ as per \cite{McDuff2000}, of a pseudo-holomorphic section, while all the other components are $\textit{branches}$ as per \cite{McDuff2000}. This is done in Section \ref{ThmProofSection} after recalling the construction of $\langle.,.\rangle_\text{FOP}$ following \cite{BaiXu2026}. Using such perspective and using Theorem \ref{mainThmI}, we show in Section \ref{ExampleSection} that the FOP Poincar\'e pairing $\langle.,.\rangle_\text{FOP}$ is different from the classical pairing $\langle.,.\rangle_\text{classical}$ by showing that
\[
S_0(e)\neq \Id
\]
in general.

\subsection*{Acknowledgment}
First and foremost, we thank Guangbo Xu for raising the question of the non-triviality of the FOP Poincar\'e pairing. In fact, the example in Section \ref{ExampleSection} is essentially due to him.

\subsection*{AI Declaration}
After completing a preliminary version of this work, we used ChatGPT to proofread our manuscript. It suggested another proof of Lemma \ref{TechnicalLemma} using the language of Floer flow modules as developed in \cite{BaiXu2026} and a shorter computation for the example in Section \ref{ExampleSection} using methods from Algebraic Geometry. Yet we chose to keep our original approach, arguments and constructions. Nevertheless, we benefited a lot from its suggestions on grammar, notations and presentation.

\section{Proof of Theorem \ref{mainThmI}}\label{ThmProofSection}
\subsection{FOP Poincar\'e Pairing}
We start by recalling some of the constructions found in \cite{BaiXu2026}. Let, $H\equiv H_t$ be a non-degenerate time-dependent $1$-periodic Hamiltonian on $X$ and denote by $\tilde H_t:=-H_{-t}$. Fix a Morse-Smale pair $(f,g)$ on $X$ and an $\omega$-compatible, time-independent almost complex structure $J$ on $X$. We give a quick recap of the construction of the FOP Poincar\'e duality as given in \cite{BaiXu2026}.

Let $\Sigma^\text{PD}:=\P^1\setminus\{0,\infty\}\cong \R_s\times S^1_t$ be a parametrized cylinder and let 
\[
\sigma^\text{PD}=H_tdt,
\]
be a Hamiltonian form. For $u:\Sigma^\text{PD}\rightarrow X$ smooth map and following the sign convention and notation in \cite{BaiXu2026}, we write
\[
\bar\partial_J^{\sigma^\text{PD}}u:=(du+X_{\sigma^\text{PD}}(u))^{0,1}.
\] 
For $\tilde x=(x,w_x)$ a capped $H$-orbit, $\tilde r =(r,w_r)$ a capped $\tilde H$-orbit and a class $A\in \Pi$, we consider $\mathcal M_A^\text{PD}(\tilde x, \tilde r)$ the moduli space of smooth maps $u:\Sigma^\text{PD}\rightarrow X$ such that:
\begin{enumerate}
    \item $\bar\partial^{\sigma^\text{PD}}_Ju=0$,
    \item $\lim_{s\rightarrow-\infty}u(s,t)=x(t)$ and $\lim_{s\rightarrow \infty}u(s,t)=r(-t)$,
    \item $[w_x\# u\# w_r]=A$.
\end{enumerate}
After constructing a normally complex Global Kuranishi chart representation of the compactification $\M_A^\text{PD}(\tilde x, \tilde r)$ compatible with its boundary stratification (c.f. Theorem $P$ and Proposition $18.2$ of \cite{BaiXu2026}) and choosing a coherent system of FOP perturbations (c.f. Theorem $N$ of \cite{BaiXu2026}), we get a pairing (c.f. Section $13.2.1$ of \cite{BaiXu2026})
\[
\Phi^\text{PD}_{H,\tilde H}:CF_*(H)\widehat{\otimes}_\Lambda CF_*(\tilde H)\rightarrow \Lambda,
\]
at the chain level, given by
\[
\Phi^\text{PD}_{H,\tilde H}(\tilde x,\tilde r):=\sum_{A\in\Pi}q^A\#^\text{FOP}\M_A^\text{PD}(\tilde x, \tilde r),
\]
where the expected dimension of $\M^\text{PD}_A(\tilde x, \tilde r)$ is zero. Now denote by $\Sigma^\text{PSS}:=\P^1\setminus\{\infty\}\cong(\R_s\times S^1_t)\cup\{z_-\}$ and set
\[
\sigma^\text{PSS}=
\begin{cases}
    0&\text{ if }s<<0,\\
    H_tdt &\text{ if }s>>0.
\end{cases}
\]
For $\tilde x=(x,w_x)$ a capped $H$-orbit, $y\in\mathrm{Crit}(f)$ a critical point of $f$ and $A\in \Pi$ we consider the moduli space $\mathcal M_A^\text{PSS}(y,\tilde x)$ of pairs $(\gamma, u)$ of smooth maps $\gamma:(-\infty, 0]\rightarrow X$ and $u:\Sigma^\text{PSS}\rightarrow X$ such that:
\begin{enumerate}
    \item $\dot\gamma+\nabla^gf(\gamma)=0$,
    \item $\gamma(-\infty)=y$,
    \item $\bar\partial^{\sigma^\text{PSS}}_Ju=0$, $\lim_{s\rightarrow \infty}u(s,t)=x(t)$,
    \item $[u\#(-w_x)]=A$ and
    \item $\gamma(0)=u(z_-)$.
\end{enumerate}
Once again, after constructing a normally complex Global Kuranishi chart representation of the compactified moduli space $\M_A^\text{PSS}(y,\tilde x)$ compatible with its boundary stratification (c.f. Theorem $S$ of \cite{BaiXu2026}) and choosing a coherent system of FOP perturbations (c.f. Theorem $N$ of \cite{BaiXu2026}), we can construct at the chain level (c.f. Theorem $E$ of \cite{BaiXu2026})
\[
\Phi_H^\text{PSS}(y):=\sum_{x,A}q^A\#^\text{FOP}\M_A^\text{PSS}(y,\tilde x)\tilde x,
\]
where the expected dimension of $\M_A^\text{PSS}(y,\tilde x)$ is zero. Such construction induces a well-defined map on homology (c.f. Theorem $F$ of \cite{BaiXu2026})
\[
\Phi_H^\text{PSS}:H_*(X;\Lambda)\rightarrow HF_{*-n}(H;\Lambda).
\]
In an analogous way (c.f. \cite{BaiXu2026} for more details), we can construct 
\[
\Phi^\text{SSP}_H:HF_*(H;\Lambda)\rightarrow H_{*+n}(X;\Lambda).
\]
\begin{remark}
    We use the Morse-Smale pair $(f,g)$ in the construction of $\Phi^\text{PSS}_H$ and $\Phi^\text{SSP}_H$, while we use the Morse-Smale pair $(-f,g)$ in the construction of $\Phi^\text{PSS}_{\tilde H}$ and $\Phi^\text{SSP}_{\tilde H}$.
\end{remark}
With this in mind, the FOP Poincar\'e pairing
\[
\langle.,.\rangle_\text{FOP}:H_*(X;\Lambda)\widehat{\otimes}_\Lambda H_*(X;\Lambda)\rightarrow\Lambda
\]
is given by 
\[
\langle a, b\rangle_\text{FOP}:=\Phi_{H,\tilde H}^\text{PD}(\Phi_{H}^\text{PSS}(a), \Phi_{\tilde H}^\text{PSS}(b)),
\]
for $a,b\in H_*(X;\Lambda)$. 

\subsection{Section Pairing}

Consider the trivial Hamiltonian fibration 
\[
\pi:P:=S^2\times X\rightarrow S^2,
\]
where we think of $S^2$ as a parametrized sphere. That is, we have an identification $S^2\cong \P^1$. We give $P$ the direct sum almost complex structure
\[
J_P:=j_{\P^1}\oplus J,
\]
so that $\pi$ is a $(J_P, j_{\P^1})$-holomorphic map, and the symplectic form
\[
\omega_P:=\omega_{FS}\oplus\omega.
\]

\begin{defn}\label{SectionModuliDefn}
    For $A\in\Pi$, we denote by $\M^\text{sec}_{0,2}(P,A)$, the moduli space of genus-zero stable $J_P$-holomorphic curves with two-marked points
    \[
    u=(h,u_X):(\Sigma,z_-,z_+)\rightarrow P=S^2\times X
    \]
    such that:
    \begin{enumerate}
        \item $\deg(h)\equiv 1$,
        \item $[u_X]=A$,
        \item $h(z_-)=0\in S^2\cong\P^1$ and $h(z_+)=\infty\in S^2\cong \P^1$.
    \end{enumerate}
\end{defn}

We observe that, as $\deg(h)=1$ and since $\pi$ is $(J_P,j_{\P^1})$-holomorphic and for our choice of $J_P$, it follows that for a given $u:(\Sigma,z_-,z_+)\rightarrow P$ as in Definition \ref{SectionModuliDefn}, there exists a unique irreducible component $\Sigma_0\subset\Sigma$ such that
\[
h|_{\Sigma_0}:\Sigma_0\rightarrow S^2\cong\P^1
\]
is a biholomorphism. In particular, $\Sigma_0$ admits a parametrization by the base of the trivial Hamiltonian fibration and thus
\[
z\mapsto(z,u_X|_{\Sigma_0}\circ(h|_{\Sigma_0})^{-1}(z))
\]
is a pseudo-holomorphic section of $P\rightarrow S^2$ with the constant section as a reference class. Moreover, by our choice of $J_P$ and using Lemma $2.9$ of \cite{McDuff2000}, it follows that all the remaining irreducible components of $\Sigma$ are mapped by $u$ into the fibres of $\pi$.

To define our section pairing, we first consider the two evaluation maps
\[
ev_{z_-},ev_{z_+}:\M^\text{sec}_{0,2}(P,A)\rightarrow X,
\]
and for $x,y\in\mathrm{Crit}(f)$, we consider the compactified moduli space 
\[
\M^\text{sec}_A(x,y):=\overline{W}^u_f(x)\times_{ev_{z_-}}\M^\text{sec}_{0,2}(P,A)\times_{ev_{z_+}}\overline{W}^s_f(y).
\]
Now using Proposition $21.6$ of \cite{BaiXu2026}, we can give $\M^\text{sec}_A(x,y)$ a normally complex Global Kuranishi chart representation compatible with its boundary stratification and using Theorem $N$ of \cite{BaiXu2026} we can take a coherent system of FOP perturbations and define a degree-zero chain map
\[
S_0(e):CM_*(f;\Lambda)\rightarrow CM_*(f;\Lambda)
\]
given by
\begin{equation}
    S_0(e)x:=\sum_{A\in\Pi, y\in\mathrm{Crit}(f)}q^A\#^\text{FOP}\M^\text{sec}_A(x,y)y,
\end{equation}
where the sum is taken over all zero-dimensional moduli spaces. Passing to homology, we get our section pairing 
\[
\langle.,.\rangle_\text{sec}:H_*(X;\Lambda)\widehat{\otimes}_\Lambda H_*(X;\Lambda)\rightarrow \Lambda
\]
given by
\begin{equation}
    \langle a, b\rangle_\text{sec}:=\langle S_0(e)a, b\rangle_\text{classical},
\end{equation}
for $a,b\in H_*(X;\Lambda)$.

The goal of this section is to identify the FOP Poincar\'e pairing of \cite{BaiXu2026} with the above section pairing. This is precisely Theorem \ref{mainThmI} and the proof follows immediately after the following observation:

\begin{lemma}\label{TechnicalLemma}
    For $z\in HF_*(H;\Lambda)$ and $b\in H_*(X;\Lambda)$ we have
    \[
    \Phi_{H,\tilde H}^\text{PD}(z, \Phi_{\tilde H}^\text{PSS}(b))=\langle \Phi_{H}^\text{SSP}(z), b\rangle_\text{classical}.
    \]
\end{lemma}

\begin{proof}[Proof of Theorem \ref{mainThmI}]
    Let $a,b\in H_*(X;\Lambda)$ and consider the trivial Hamitonian fibration 
    \[
    S^2\times X\rightarrow S^2.
    \]
    Note that, by Corollary $1.4$ of \cite{BaiXu2026}, we have
    \[
    S_0(e)=\Phi^\text{SSP}_H\circ \Phi^\text{PSS}_{H}.
    \]
    On the other hand, by Corollary $13.8$ of \cite{BaiXu2026}, we have that $\Phi^\text{cont}_{H,H}$ is chain homotopic to the identity and hence, 
    \[
    S_0(e)=\Phi^\text{SSP}_H\circ\Phi^\text{cont}_{H, H}\circ\Phi^\text{PSS}_{H}
    \]
    on $H_*(X;\Lambda)$. Now Theorem \ref{mainThmI} follows from Lemma \ref{TechnicalLemma} for $z:=\Phi^\text{PSS}_{H}(a)$.
\end{proof}

The proof of Lemma \ref{TechnicalLemma} follows from a rather standard cobordism argument in Floer theory. Namely, we will consider a family moduli space interpolating between the chain operations
\[
\langle .,.\rangle_\text{classical}\circ(\Phi^\text{SSP}_H\otimes \Id):CF_*(H)\widehat{\otimes}_\Lambda CM_*(-f)\rightarrow \Lambda
\]
and 
\[
\Phi^\text{PD}_{H,\tilde H}\circ(\Id\otimes \Phi^\text{PSS}_{\tilde H}): CF_*(H)\widehat{\otimes}_\Lambda CM_*(-f)\rightarrow\Lambda. 
\]
We give the construction of such moduli space in the following subsection.

\subsection{Family Moduli Space}
In this subsection we prove Lemma \ref{TechnicalLemma}, which in return completes the proof of Theorem \ref{mainThmI}.

Let $\beta:\R_s\rightarrow [0,1]$ be a non-decreasing smooth bump function such that:
\[
\beta(s) =
\begin{cases}
   0\text{ if }s\leq -1,\\
   1\text{ if }s\geq 1.
\end{cases}
\]
We give the two-punctured sphere $S^2\setminus\{z_-,z_+\}$, holomorphic coordinates and identify it with $\R_s\times S^1_t$. For $R\geq R_0>1$ where $R_0$ is sufficiently large, we consider
\[
Z^-:=(-\infty,0]_s\times S_t^1\text{ and }C_R:=((-\infty, R]_{\tilde s}\times S_{\tilde t}^1)\cup\{z_+\},
\]
where $C_R$ is thought of as $\textit{filling}$ the negative puncture of $(-\infty,R]\times S^1$ with $z_+$. We define,
\[
\Sigma_R:=Z^-\sqcup_\sim C_R\text{ where, }(0,t)\sim(R,-t).
\]
That is, on coordinates we have $(\tilde s, \tilde t):=(R-s, -t)$.
Moreover, we set
\[
\sigma_R:=\beta(R-s)H_tdt.
\]
It is important to note that
\[
\Sigma_R=(\R\times S^1)\cup\{z_+\}\cong \P^1\setminus\{\infty\},
\]
where the identification is given by $z=e^{-2\pi(s+it)}$ and by construction of $\Sigma_R$, and as $(\tilde s, \tilde t)=(R-s, -t)$ we have, 
\[
\sigma_R=
\begin{cases}
    H_tdt&\text{ on }Z^-,\\
    \beta(\tilde s)\tilde H_{\tilde t}d\tilde t&\text{ on }C_R.
\end{cases}
\]
To avoid notational clutter and following the notations and sign convention of \cite{BaiXu2026}, for $u:\Sigma_R\rightarrow X$ a smooth map, we will write
\[
X_{\sigma_R}(u):=\beta(R-s)X_{H_t}dt\text{ and }\bar\partial_J^{\sigma_R}u:=(du+X_{\sigma_R}(u))^{0,1}.
\]

Now let $\tilde x=(x,w_x)$ be a capped $H$-orbit, $y\in\mathrm{Crit}(-f)=\mathrm{Crit}(f)$ a critical point of $f$ and $A\in\Pi$ a class. We will be interested in the $R$-parametrized moduli space $\mathcal M_A(\tilde x,y)$ consisting of tuples $(R,u,\gamma)$ such that:
\begin{enumerate}
    \item $R\geq R_0$,
    \item $u:\Sigma_R\rightarrow X$ smooth map satisfying $\bar\partial_J^{\sigma_R}u=0$ and $\lim_{s\rightarrow -\infty}u(s,t)=x(t)$,
    \item $\gamma:(-\infty,0]_\tau\rightarrow X$ smooth map satisfying $\dot{\gamma}+\nabla^g(-f)(\gamma)=0, \lim_{\tau\rightarrow -\infty}\gamma(\tau)=y$ and $\gamma(0)=u(z_+)$,
    \item $[w_x\#u]=A$.
\end{enumerate}

The key technical point is to give $\M_A(\tilde x, y)$, the $\textit{compactified}$ family moduli space, a normally complex derived orbifold chart representation, say $(U,E,S)$, which is compatible in the sense of \cite{BaiXu2026} to its boundary stratification, and choose a coherent system of FOP perturbations, say $s:U\rightarrow E$. Such constructions are given (after some minor changes) by Theorem $12.6$, Proposition $12.3$ and Lemma $26.6$ of \cite{BaiXu2026}.

\begin{proof}[Proof of Lemma \ref{TechnicalLemma}]
    Let $\tilde x$ be a capped $H$-orbit, $y\in\mathrm{Crit}(f)$ and $A\in\Pi$ such that the expected dimension of the family moduli space $\M_A(\tilde x,y)$ is one. Let $(U,E,S)$ be a normally complex derived orbifold chart representation of $\M_A(\tilde x,y)$ as above, and $s:U\rightarrow E$ an FOP perturbation as above. Consider the closure of the free part of the zero locus of $s$
    \[
    \mathcal Z_A(\tilde x,y):=\overline{s^{-1}(0)\cap U_\text{free}}
    \]
    and note that it is a compact oriented $1$-dimensional pseudo-manifold with boundaries. By compatibility of our FOP perturbation, we get that the boundary points of $\mathcal Z_A(\tilde x, y)$ corresponding to $R=R_0$, computes 
    \[
    \langle \Phi^\text{SSP}_H(\tilde x),y\rangle_\text{classical}.
    \]
    On the other hand, the boundary points corresponding to $R=\infty$ are of the form
    \[
        \bigsqcup_{r, B+C=A}\M^\text{PSS}_{\tilde H, B}(y,r)\times \M^\text{PD}_{H,\tilde H, C}(\tilde x, r),
    \]
    which computes
    \[
    \Phi^\text{PD}_{H,\tilde H}(\tilde x,\Phi^\text{PSS}_{\tilde H}(y)).
    \]
    The other boundary points of $\mathcal Z_A(\tilde x, y)$ correspond to Floer breakings at the incoming cylinderical end or Morse breakings along the gradient line, happening at a fixed $R>R_0$. Now applying Lemmas $7.19$ and $7.20$ of \cite{BaiXu2026}, it follows that
    \[
    \Phi^\text{PD}_{H,\tilde H}(\tilde x,\Phi^\text{PSS}_{\tilde H}(y))-\langle\Phi^\text{SSP}_H(\tilde x), y\rangle_\text{classical}=K(d^\text{Floer}_H\tilde x, y)+(-1)^{|\tilde x|}K(\tilde x, d^\text{Morse}_{-f}y),
    \]
    where $|\tilde x|=n-\mathrm{CZ}(\tilde x)$ such that $\mathrm{CZ}(\tilde x)$ is the Conley-Zehnder index of $\tilde x$ and $K$ is the homotopy of Lemma $7.20$ and Proposition $7.32$ of \cite{BaiXu2026}, given at the chain level by
    \[
    K(\tilde x, y):=-\sum_{A\in\Pi}q^A\#^\text{FOP}\mathcal{Z}_A(\tilde x, y)
    \]
    where the sum is taken over all moduli spaces of expected dimension zero. Now the result follows after passing to homology.
\end{proof}

\section{A Non-trivial Example} \label{ExampleSection}
In this section we give an explicit example showing that the FOP Poincar\'e pairing of \cite{BaiXu2026} is different from the classical one. 

Let $X:=\P_{\P^1}(\mathcal O\oplus\mathcal O(-1)^{\oplus 3})$ together with its canonical projection $\pi_X:X\rightarrow\P^1 \cong\P(\mathcal O)$. We denote by
\[
S:=\P(\mathcal O)\text{ and }i:S\hookrightarrow X,
\]
the canonical inclusion. Let $S^2\cong \P^1$ be a parametrized sphere and let $\Sigma$ be a genus-zero nodal curve. In the view of Theorem \ref{mainThmI}, we will be interested in the moduli space of stable holomorphic maps or sections
\[
u=(h,u_X):\Sigma\rightarrow S^2\times X
\]
representing the class $(1, [2S])\equiv(1,2)$, together with two marked points $z_1,z_2\in \Sigma$ such that
\[
h(z_1)=0\in S^2\cong\P^1 \text{ and }h(z_2)=\infty\in S^2\cong\P^1.
\]
We follow the approach of Section $2$ of \cite{RabahThesis} and start by observing the following Lemma:

\begin{lemma}\label{imageLemma}
    Given any $u:\Sigma\rightarrow S^2\times X$ as above, the image of $u_X$ is identically equal to $S$.
\end{lemma}

\begin{proof}
    Using homogeneous coordinates on $X=\P_{\P^1}(\mathcal O\oplus\mathcal O(-1)^{\oplus 3})$ and for $x\in X$, we can write 
    \[
    x=(\ell,[c:v_1:v_2:v_3])
    \]
    such that $\ell\subset \C^2$ is a line, $c\in \C$ and $v_i\in \ell$ for $i=1,2,3$. In particular, $S\cong\{(\ell,[1:0:0:0]):\ell\in\P^1\}$. We define 
    \[
    \Phi(x):=[c:v_1:v_2:v_3]\in\P(\underline \C^{\oplus 7})\cong \P^6.
    \]
    Observe that $\Phi$ is a well-defined holomorphic map such that:
    \[
    \Phi(S)=[1:0:0:0]\text{ and}
    \]
    $\Phi|_{X\setminus S}$ is an injective holomorphic map. Now let $u=(h,u_X):\Sigma\rightarrow S^2\times X$ be a stable holomorphic map of degree $(1,2)$ as above and write 
    \[
    \Sigma=\bigcup_v\Sigma_v
    \]
    as a union of irreducible components. Noting that $[u_X]=2[S]$ and after denoting the Fubini-Study form on $\P^6$ by $\omega_{FS}$, we get
    \[
    \sum_v\int_{\Sigma_v}(\Phi\circ u_X)^*\omega_{FS}=2\langle\Phi^*\omega_{FS},[S]\rangle=0 
    \]
    as $\Phi(S)=[1:0:0:0]$. Therefore, $\Phi\circ u_X:\Sigma\rightarrow \P^6$ is constant. As $[u_X]=2[S]\neq0$, it follows that there exists some $v$ such that $u_X|_{\Sigma_v}:\Sigma_v\rightarrow X$ is non-constant and since $\Phi|_{X\setminus S}$ is injective, it follows that $\Phi\circ u_X(\Sigma_v)=[1:0:0:0]$. As $\Sigma$ is a connected tree of spheres, we can use the matching conditions on its nodes to deduce that $\Phi\circ u_X(\Sigma)=[1:0:0:0]$. Therefore, $u_X(\Sigma)\subseteq S$. On the other hand, as $\deg(\pi_X|_S)=1$, it follows that $\deg(\pi_X\circ u_X)=2$ and hence $\pi_X\circ u_X$ is surjective. Therefore, $u_X(\Sigma)\equiv S$ as desired.
\end{proof}

Having Lemma \ref{imageLemma} in mind, we consider the following moduli spaces:

\begin{defn}\label{moduliDefn}
    Let $\M$ be the section moduli space given by:
    \[
    \M:=\{[u=(h,u_X);z_1,z_2]\in\M_{0,2}(S^2\times X,(1, [2S])):h(z_1)=0\in S^2\cong\P^1, h(z_2)=\infty\in S^2\cong\P^1\}.
    \]
We denote by
\begin{align*}
    ev_X:\M &\rightarrow X\times X\\
    [u=(h,u_X);z_1,z_2] &\mapsto(u_X(z_1),u_X(z_2))
\end{align*}
the evaluation map and for $p\neq q\in S$ we denote by
\[
\M_{p,q}:=ev_X^{-1}(p,q).
\]
\end{defn}

In this section, we will give the moduli spaces in Definition \ref{moduliDefn} a normally complex derived orbifold chart representation and compute their FOP virtual fundamental class. To do so, we will also need the following moduli spaces:

\begin{defn}
    Let 
\[
\mathcal N:=\{[u=(h,f);z_1,z_2]\in\M_{0,2}(S^2\times S, (1, [2S])): h(z_1)=0\in S^2\cong\P^1, h(z_2)=\infty\in S^2\cong\P^1\}
\]
be the moduli space of genus-zero stable holomorphic maps representing the class $(1,[2S])\in H_2(S^2\times S;\Z)$. We denote by
\[
ev_S:\mathcal N\rightarrow S\times S,
\]
the evaluation map on $S\times S$ and for $p\neq q\in S$, we set
\[
\mathcal{N}_{p,q}:=ev_S^{-1}(p,q).
\]

\end{defn}

\begin{lemma}\label{orbifoldLemma}
    Both $\mathcal N$ and $\mathcal N_{p,q}$ are smooth complex orbifolds of $\dim_\C \mathcal N=5$ and $\dim_\C \mathcal N_{p,q}=3$.
\end{lemma}

\begin{proof}
    To show that $\mathcal N$ is a smooth complex orbifold, we adhere to Theorem 2 of \cite{FP97}. As for its dimension, we use the fact that  
    \[
    \langle c_1(TS^2\oplus TS),(1, [2S])\rangle=6.
    \]
    As for the second claim, it suffices to show that the evaluation map
    \[
    ev_S:\mathcal N\rightarrow S\times S
    \]
    is an equivariant smooth submersion onto $(S\times S)\setminus\Delta$, for which we argue locally as follows:

    Let $[u=(h,f);z_1,z_2]\in\mathcal N$ and consider an orbifold chart around it of the form $(U, \Aut(u))$. Let $(v=(v_1,v_2);w_1,w_2)\in U$ and for $\gamma\in \Aut(u)$, we have
    \[
    [v;w_1,w_2]=[v\circ\gamma^{-1}; \gamma(w_1),\gamma(w_2)].
    \]
    Therefore, $ev_S|_U(\gamma.(v;w_1,w_2))= ev_S(v;w_1,w_2)$ and thus $ev_S$ is $\Aut(u)$-equivariant with the understanding that $\Aut(u)$ acts trivially on $S\times S$. To show that $ev_S$ is submersive, we let $[u=(h,f);z_1,z_2]\in \mathcal N$ and denote by $p=f(z_1)$ and $q=f(z_2)$. We assume that $p\neq q$ and let $V\in H^0(S;TS)$ be a holomorphic vectorfield. After considering the flow of $V$ in $S$ and composing it with $f$, we get a vectorfield $v\in TU$ such that $d_{u}ev_S(v)=(V(p), V(q))$. Now after identifying $S\cong \P^1$ and noting that the kernel of $V\mapsto (V(p), V(q))$ is given by $H^0(S; TS(-p-q))$, the claim follows by Riemann-Roch.
\end{proof}

In fact, using the same argument as in the proof of Lemma \ref{orbifoldLemma}, we can show that both $\M$ and $\M_{p,q}$ are smooth complex orbifolds of $\dim_\C \M=5$ and $\dim_\C \M_{p,q}=3$. In particular, $(\M, \underline 0, 0)$ and $(\M_{p,q},\underline 0, 0)$ serve as derived orbifold chart representations of $\M$ and $\M_{p,q}$, respectively. On the other hand, it is important to note that $\M\equiv \mathcal N$ and $\M_{p,q}\equiv \mathcal N_{p,q}$ as sets, yet as $\textit{moduli spaces}$ they are different and carry different virtual fundamental classes. For this reason and for the purposes intended in this note, we give the following construction:

Denote by $N$ the holomorphic normal bundle of $S\subset X$ and note that $N\cong\mathcal O_S(-1)^{\oplus 3}$. Fix a Hermitian metric on $\mathcal O_S(-1)\rightarrow S$ and let $\nabla$ be the corresponding Chern connection and we abuse notation and denote by $\nabla$ the direct sum connection on $\pi_N:N\rightarrow S$. For $\tilde u:(\Sigma,j)\rightarrow (N,J_N)$ a smooth map and using the connection $\nabla$ on $N\rightarrow S$, we can write 
\[
\Bar{\partial}_{j,J_N}\tilde u=(\bar\partial_{j, J_S}u,\tilde u^*\nabla^{0,1}\eta),
\]
where $u=\pi_N\circ\tilde u$ and $\eta$ and smooth section of $\tilde u^*N\rightarrow \Sigma$. In particular, $\tilde u$ is a holomorphic map if and only if $u:\Sigma\rightarrow S$ is a holomorphic map and $\eta$ is a holomorphic section of $\tilde u^*N\rightarrow \Sigma$. On the other hand, if we use the exact sequence of vectorbundles over $S$
\[
0\rightarrow TS\rightarrow TX|_S\rightarrow N\rightarrow 0
\]
and linearize $\bar\partial_{j,J_X}$ with respect to a connection on $TX$ that splits into the chosen Chern connection on $N\rightarrow S$, we can write
\[
D_{\tilde u}\bar\partial_{j,J_X}=D_u\bar\partial_{j, J_S}\oplus \tilde u^*\nabla^{0,1}.
\]
Thus, assuming that $u:\Sigma\rightarrow S$ is unobstructed, that is $D_u\bar\partial_{j,J_S}$ is surjective, and using elliptic regularity, it follows that 
\[
\mathrm{coker}(D_{\tilde u}\bar\partial_{j,J_N})= H^1(\Sigma,\tilde u^*N).
\]
\begin{rmk}
    As $\Sigma$ is simply connected and since $\Sigma$ is a wedge of spheres and hence $H^{0,2}(\Sigma;\C)=\{0\}$, it follows that $\tilde u^* \mathcal O_S(-1)\rightarrow \Sigma$ is a holomorphic vectorbundle and such holomorphic structure is unique.
\end{rmk}

\begin{lemma}\label{constantRank}
    Let $\Sigma$ be a nodal genus-zero curve and $u=(h,u_X):\Sigma\rightarrow S^2\times X$ be a holomorphic map representing the class $(1,[2S])$. Then,
    \[
    \dim_\C H^0(\Sigma;u_X^*N)=0\text{ and }\dim_\C H^1(\Sigma;u_X^*N)=3.
    \]
\end{lemma}

\begin{proof}
    Essentially this is a direct application of Riemann-Roch, Serre duality and elliptic regularity. Nevertheless, we lay down the details.

    First we note that using Lemma \ref{imageLemma}, we have $u_X(\Sigma)\equiv S$ and in particular, $u_X^*N\rightarrow\Sigma$ is a well-defined holomorphic vectorbundle over $\Sigma$. As $\Sigma$ is a tree of spheres and since $N\cong\mathcal O_S(-1)^{\oplus 3}$, it suffice to consider the case $u_X^*\mathcal{O}_S(-1)\rightarrow \Sigma$. Write $\Sigma=\bigcup_v\Sigma_v$ as a union of irreducible components and for each $v$ let $d_v:=\deg(u_X|_{\Sigma_v})$. We use the Chern connection $\nabla$ on $\mathcal O_S(-1)\rightarrow S$ and to simplify our notation, we let $\Bar{\partial}^\nabla:=u_X^*\nabla^{0,1}\mathcal{O}(-1)$. By Riemann-Roch and after noting that $\sum_v d_v=2$, we have
    \[
    \mathrm{ind}_\C(\Bar{\partial}^\nabla)=\sum_v(1-d_v)-\#\{nodes\}=-1.
    \]
    On the other hand, using Serre duality we have
    \[
    \dim_\C H^0(\Sigma;u_X^*\mathcal O_S(-1))=0.
    \]
    After using elliptic regularity to identify $\ker (\Bar{\partial}^\nabla)\cong H^0(\Sigma;u_X^*\mathcal O_S(-1))$ and $\mathrm{coker}(\bar\partial^\nabla)\cong H^1(\Sigma;u_X^*\mathcal O_S(-1))$, the result follows.
\end{proof}

For an element $[u=(h,u_X);z_1,z_2]\in\M$, consider the vectorspace $H^1(\Sigma; u_X^*\mathcal O_S(-1))$ and denote by $\Aut(u)$ its automorphism group. Noting that for any $\gamma\in\Aut(u)$, $(\gamma^{-1})^*u_X^*\mathcal O_S(-1)\cong u_X^*\mathcal O_S(-1)$, we observe that $\Aut(u)$ induces a complex-linear representation on $H^1(\Sigma, u_X^*\mathcal O_S(-1))$
   \[
   \rho_u:\Aut(u)\rightarrow \mathrm{GL}_\C(H^1(\Sigma,u_X^*\mathcal O_S(-1)))
   \]
   given by 
\[
(\rho_u(\gamma).\beta)_z(v):=\beta_{\gamma^{-1}(z)}(d_z\gamma^{-1}(v)),
\]
where $z\in \Sigma$ is a smooth point, $\beta\in\Omega^{0,1}(\Sigma; u_X^*\mathcal O_S(-1))$ and $v\in T_z\Sigma$.

Now for $[u=(h,f);z_1,z_2]\in\mathcal N$, we denote by $L_u:=H^1(\Sigma,f^*\mathcal O_S(-1))$, $L:=\bigcup_{u\in\mathcal N}L_u/\Aut(u)$ and set 
\[
\mathrm{Ob}:=L^{\oplus 3}.
\]

\begin{prop}\label{GKCProp}
    The tuple $(\mathcal N,\mathrm{Ob},0)$ is a normally complex derived orbifold chart representing the moduli space $\M$. Similarly, $(\mathcal N_{p,q},\mathrm{Ob}|_{\mathcal N_{p,q}},0)$ is a normally complex derived orbifold chart representing the moduli space $\M_{p,q}$.
\end{prop}

\begin{proof}
    Having the above discussion and Lemma \ref{orbifoldLemma} in mind, it suffices to show that $(\mathcal N,\mathrm{Ob}, 0)$ is a derived orbifold chart representing $\M$. To do so, we follow the arguments of Section $2.4$ of \cite{Zinger2011}.
    
    Let $[u=(h,u_X);z_1,z_2]\in\M$ and notice that by Lemma \ref{imageLemma}, it follows that we have a splitting of vectorbundles over $\Sigma$
    \[
    u^*T(S^2\times X)\cong h^*TS^2\oplus u_X^*TS\oplus u_X^*N.
    \]
    Moreover and also using Lemma \ref{imageLemma}, it follows that there exists a holomorphic map $f:\Sigma\rightarrow S$ such that $u_X=i\circ f$. Using a connection on $T(S^2\times X)$ that restricts to the above choice of connection $\nabla$ on $N\rightarrow S$, it follows that we have a splitting
    \[
    D_u\bar\partial_{j,J}=\bar\partial_{h^*TS^2}\oplus\bar\partial_{f^*TS}\oplus f^*\nabla^{0,1}.
    \]
    Thus, Lemma \ref{constantRank} implies that the family $[u;z_1,z_2]\in\mathcal N\mapsto f^*\nabla^{0,1}$ is an injective family of Cauchy-Riemann operators. On the other hand, using Serre duality and Carleman similarity principle, we can identify $\mathrm{Ob}\rightarrow \mathcal N$ by the $L^2$-adjoint of the kernel bundle of the family of Cauchy-Riemann operators $[u;z_1,z_2]\in\mathcal N\mapsto \ker (f^*\nabla^{0,1})^*$, where $(f^*\nabla^{0,1})^*$ is the $L^2$-adjoint of $f^*\nabla^{0,1}$. Now the arguments of Section $2.4$ of \cite{Zinger2011} show that $\mathrm{Ob}\rightarrow\mathcal N$ is an orbibundle while, Lemma \ref{orbifoldLemma} and the discussion after its proof show that $(\mathcal{N}, \mathrm{Ob}, 0)$ is a derived orbifold chart representing $\M$. As for the second claim, it follows from the same argument above, after noting that $ev_X=(i\times i)\circ ev_S$ and that $ev_S$ is a submersion onto $(S\times S)\setminus\Delta$.
\end{proof}

\begin{prop}\label{EulerNumProp}
    The ordinary rational Euler number of $\mathrm{Ob}|_{\mathcal N_{p,q}}\rightarrow \mathcal N_{p,q}$ is zero.
\end{prop}

\begin{proof}
    The key point in our argument is to use the functoriality properties of Euler classes on orbibundles to do the computations in an $\textit{easier}$ setting.

   We first consider the moduli space of stable genus-zero holomorphic maps $v:\Sigma\rightarrow X$ with no marked points and representing the class $2[S]$ for which we will denote by $\mathcal M$. Using Lemma \ref{imageLemma}, it follows that $v(\Sigma)\equiv S$. On the other hand, by Theorem $2$ of \cite{FP97} we have that the moduli space of stable genus-zero holomorphic maps $f:\Sigma\rightarrow S$ representing the class $2[S]$
   \[
   \M_{0,0}(S,2[S])
   \]
   is a smooth complex orbifold. Given a holomorphic map $v:\Sigma\rightarrow X$ such that $v(\Sigma)\equiv S$, we have the following exact sequence of holomorphic vectorbundles over $\Sigma$:
   \[
   0\rightarrow v^*TS\rightarrow v^*TX\rightarrow v^*N\rightarrow 0.
   \]
   After fixing a Hermitian metric of $\mathcal O_S(-1)\rightarrow S$ and considering its Chern connection, we can write $D_v\bar\partial_{j,J}$ the linearization of $\Bar{\partial}_{j,J}$ at $v$ as 
   \[
   D_v\bar\partial_{j,J}=(D_{\pi\circ v}\bar\partial_{j,J_S}, v^*\nabla^{0,1}).
   \]
   By Riemann-Roch and Serre duality, we get that 
   \[
   L_v:=H^1(\Sigma, v^*\mathcal{O}_S(-1))
   \]
   has constant rank (c.f. the proof of Lemma \ref{constantRank}) and hence using Section $2.4$ of \cite{Zinger2011} (c.f. the proof of Proposition \ref{GKCProp}), it follows that
   \[
   L:=\bigcup_{v\in\M_{0,0}(S,2[S])} L_v/\Aut(v)\rightarrow \M_{0,0}(S,2[S])
   \]
   is a well-defined orbibundle such that
   \[
    (\M_{0,0}(S,2[S]), L^{\oplus 3}, 0) 
   \]
   is derived orbifold chart representing the moduli space $\mathcal M$. 

   Now let $u=(h,f):\Sigma\rightarrow S^2\times S$ be a stable holomorphic map representing an element of $\mathcal N_{p,q}$ and let 
   \[
   c:\Sigma\rightarrow \Sigma^{st}
   \]
   be the contraction map that forgets the two marked points on $\Sigma$ and contracts any unstable component of $\Sigma$ where $f$ is constant on. Let $r(f):\Sigma^{st}\rightarrow S$ be the corresponding stable genus-zero map and note that $[r(f)]=2[S]$ and that $f(\Sigma)=r(f)\circ c(\Sigma)$. In particular, such construction provides us with an equivariant continuous forgetful map 
   \[
   r:\mathcal N_{p,q}\rightarrow \M_{0,0}(S,2[S]).
   \]
   
   \begin{lemma}\label{orbibundleISOLemma}
       We have an isomorphism at the level of orbibundles over $\mathcal N_{p,q}$ between $r^*L^{\oplus 3}\cong \mathrm{Ob}|_{\mathcal N_{p,q}}$.
   \end{lemma}
   
   \begin{proof}[Proof of Lemma]
   Having the arguments of Section $2.4$ of \cite{Zinger2011} at hand and since we are only dealing with the genus-zero case, it suffices to show that $r$ induces an equivariant bundle isomorphism on each trivializing uniformizing neighborhood of $L\rightarrow\M_{0,0}(S,2[S])$. 
   
   Let $f:\Sigma\rightarrow S$ be a holomorphic map representing an element of $\M_{0,0}(S,2[S])$ and consider $\mathcal{O}_S(-1)\rightarrow S$. Observe that $c$ induces a $\C$-linear isomorphism 
   \[
   c^*:H^1(\Sigma^{st}, r(f)^*\mathcal O_S(-1))\xrightarrow{\cong} H^1(\Sigma, f^*\mathcal O_S(-1)).
   \]
   To see this, first we note that as $c$ is a holomorphic map and after denoting $\bar\partial^\nabla_\Sigma:=f^*\nabla^{0,1}$ and $\bar\partial^\nabla_{\Sigma^{st}}:=r(f)^*\nabla^{0,1}$ for the Chern connection $\nabla$ on $\mathcal O_S(-1)\rightarrow S$, we have
   \[
   c^*\circ\bar\partial^\nabla_{\Sigma^{st}}=\bar\partial^\nabla_{\Sigma}\circ c^*
   \]
   and hence $c^*:H^1(\Sigma^{st}, r(f)^*\mathcal O_S(-1))\rightarrow H^1(\Sigma, f^*\mathcal O_S(-1))$ is a well-defined linear map. Second we note that, by Riemann-Roch and Serre duality, and using the fact that both $\Sigma$ and $\Sigma^{st}$ are connected trees of spheres, it follows that
   \[
   \dim_\C H^1(\Sigma,f^*\mathcal O_S(-1))=\dim_\C H^1(\Sigma^{st},r(f)^*\mathcal O_S(-1))\equiv 1.
   \]
   Thus it suffices to show that $c^*$ is surjective. To do so, we argue as follows:

   Let $a\in S$ be a regular value of $r(f):\Sigma^{st}\rightarrow S$ away from the image of nodal points of $\Sigma^{st}$ and as $[r(f)]=2[S]$ let $x_1,x_2$ be the preimages of $a$. Let $s_a:\Sigma^{st}\rightarrow \mathcal{O}_S(1)$ be a holomorphic section of simple zero at $a\in S$ and consider the following exact sequence of holomorphic line bundles over $\Sigma^{st}$:
   \[
   0\rightarrow r(f)^*\mathcal O_S(-1)\xrightarrow{ -.r(f)^*s_a^*}\mathcal O_{\Sigma^{st}}\hookrightarrow\mathcal{O}_{x_1,x_2}\rightarrow 0.
   \]
   Noting that $H^0(\Sigma^{st}, r(f)^*\mathcal O_S(-1))=\{0\}= H^1(\Sigma^{st}, \mathcal O_{\Sigma^{st}})$, we get the following exact sequence on homology:
   \[
   0\rightarrow H^0(\Sigma^{st},\mathcal O_{\Sigma^{st}})\xrightarrow{ev}\C^2\xrightarrow{\delta_{r(f)}}H^1(\Sigma^{st}, r(f)^*\mathcal O_S(-1))\rightarrow 0.
   \]
   Now the map $ev$ is given by evaluation of holomorphic functions at $x_1, x_2$. Namely, 
   \[
   h\in H^0(\Sigma^{st}, \mathcal{O}_{\Sigma^{st}})\mapsto(h(x_1), h(x_2))\in\C^2
   \]
   and as $\Sigma^{st}$ is compact it follows that any such $h$ is constant. Therefore, 
   \[
   \ker (\delta_{r(f)})=\{(k,k)\in\C^2:k\in\C\}
   \]
   and in particular 
   \[
   \delta(1,0)\neq 0\in H^1(\Sigma^{st}, r(f)^*\mathcal O_S(-1)).
   \]
   Now denote by $\tilde x_1, \tilde x_2\in \Sigma$ the $c$-lifts of $x_1,x_2\in \Sigma^{st}$ respectively. Repeat the above argument on the exact sequence over $\Sigma$:
   \[
   0\rightarrow f^*\mathcal{O}_S(-1)\xrightarrow{-.f^*s_a^*}\mathcal O_{\Sigma}\rightarrow \mathcal O_{\tilde x_1, \tilde x_2}\rightarrow 0
   \]
   and noting that $f=r(f)\circ c$ and $c^*\delta_{r(f)}(1,0)=\delta_{f}(1,0)$, it follows that
   \[
   c^*:H^1(\Sigma^{st}, r(f)^*\mathcal O_S(-1))\rightarrow H^1(\Sigma, f^*\mathcal O_S(-1))
   \]
   is surjective.

   It remains to show that such fibrewise isomorphism is equivariant. To do so, we argue pointwise as follows:

    Let $\gamma\in \Aut(u)$, $\alpha\in\Omega^{0,1}(\Sigma^{st}; r(f)^*\mathcal O_S(-1))$, $z\in\Sigma^{st}$ a smooth point and $v\in T_z\Sigma^{st}$. Recall that,
\[
(\rho_u(\gamma).(c^*\alpha))_z(v)= \alpha_{c(\gamma^{-1}(z))}(d_{\gamma^{-1}(z)}c\circ d_z\gamma^{-1}(v)).
\]
On the other hand, if we denote by $\bar\gamma$ the induced automorphism of $r(f):\Sigma^{st}\rightarrow S$ and note that $c\circ\gamma^{-1}=\bar\gamma^{-1}\circ c$, we get
\[
c^*(\rho_{r(f)}(\bar\gamma).\alpha)_z(v)=\alpha_{\bar\gamma^{-1}(c(z))}(d_{c(z)}\bar\gamma^{-1}\circ d_zc(v)).
\]
Therefore, $\rho_u(\gamma).(c^*[\alpha])=c^*(\rho_{r(f)}(\bar\gamma).[\alpha])$ as desired. 

This shows that $r$ induces a bundle isomorphism on each trivializing uniformizing neighborhood of the form $(U, \Aut(u))$ and thus the arguments of Section $2.4$ of \cite{Zinger2011} completes the proof.
   \end{proof}

Noting that $\dim_\C\M_{0,0}(S,2[S])=2$ while $\mathrm{rank}_\C L^{\oplus 3}=3$, the result follows from the functoriality properties of Euler classes.
\end{proof}

\begin{prop}\label{isotropyCLASSIFICATION}
    There are exactly two points $x_1,x_2\in \mathcal N_{p,q}$ having non-trivial isotropy groups. Moreover, at each of these points we have:
    \begin{enumerate}
        \item The isotropy group $I_{x_i}$ is isomorphic to $\Z/2$ and
        \item the isotropy group $I_{x_i}$ acts on both of $T_{x_i}\mathcal N_{p,q}\cong\C^3$ and $(\mathrm{Ob}|_{\mathcal N_{p,q}})_{x_i}\cong\C^3$ by multiplication by $-1$, for $i=1,2$.
    \end{enumerate}
\end{prop}

\begin{proof}
    Let $[u=(h,f);z_1,z_2]\in \mathcal N_{p,q}$ and consider the underlying holomorphic map $u:\Sigma\rightarrow S^2\times S$. In principle, the first claim of the statement follows from an application of Lemma $2.9$ of \cite{McDuff2000} after considering $u$ as a holomorphic section of the trivial Hamiltonian fibration $S^2\times S\rightarrow S^2$. For such reason, we will use the terminology therein.

    We recall that, $u:\Sigma\rightarrow S^2\times S$ represents the class $(1,2[S])$. Moreover, we have
    \[
    (h(z_1), f(z_1))=(0,p)\text{ and }(h(z_2),f(z_2))=(\infty, q),
    \]
    with $p\neq q$. Now write $\Sigma=\bigcup_v\Sigma_v$ as a union of its irreducible components and note that by Lemma $2.9$ of \cite{McDuff2000}, it follows that there exists a unique component $\Sigma_0$ of $\Sigma$, called the $\textit{stem}$, such that $\deg(h|_{\Sigma_0})\equiv 1$ and all the other components of $\Sigma$, called the $\textit{branches}$, lie in the fibres of $S^2\times S\rightarrow S^2$. We consider the following cases:\\
    $\textbf{Case 1: }\deg(f|_{\Sigma_0})=2$.

    By degree reasons, it follows that all the other components of $\Sigma$ are branches and are ghost bubbles. As $p\neq q$, it follows that the marked points $z_1$ and $z_2$ cannot be on the same ghost component. By stability, it follows that even if a ghost component carries one of the marked points, it would remain unstable. Thus, $\Sigma=\Sigma_0$ and hence $\Aut(u)=\Id$ as for any $\gamma\in\Aut(u)$, we have $h\circ\gamma=h$ and $\deg(h|_{\Sigma_0})=1$, and hence $\gamma|_{\Sigma_0}=\Id_{\Sigma_0}$.\\
    $\textbf{Case 2: }$ There exists two distinct components $\Sigma_1, \Sigma_2$ of $\Sigma$ such that $\deg(f|_{\Sigma_i})=1$ for $i=1,2$.

    Consider the dual graph of $(\Sigma;z_1,z_2)$ and consider the minimal path joining $z_1$ to $z_2$. Observe that, at least one of the vertices on such a path represents $\Sigma_1$ or $\Sigma_2$, as otherwise $f$ is constant on each vertex of this path and hence $p=q$. Similarly, such path will contain the stem $\Sigma_0$ as $h(z_1)\neq h(z_2)$. Now let $\gamma\in\Aut(u)$ and note that $\gamma$ fixes such path, as $\gamma(z_i)=z_i$. In particular by minimality of such path, it fixes the vertex on such path corresponding to $\Sigma_1$ or $\Sigma_2$, which in return will fix the remaining component that corresponds to the remaining class $[S]$ as $f$ is non-constant there. As for the ghost bubbles and to avoid notational clutter, we assume without loss of generality that $\Sigma_1$ belongs to such minimal path. By the same stability argument as in the above case, a ghost bubble can only occur when it carries a marked point and two nodal points corresponding to attaching it to $\Sigma_0$ and $\Sigma_2$, as $h(z_1)\neq h(z_2)$. On the other hand, a ghost bubble can occur carrying three nodal points corresponding to the stem and to $\Sigma_i$ for $i=1,2$. Therefore, $\gamma=\Id$ on such ghost bubble component and hence $\Aut(u)=\Id$. \\
 $\textbf{Case 3: }$ There exists a component $\Sigma_1$ corresponding to a branch such that $\deg(f|_{\Sigma_1})=2$.

    Once again, stability forces ghost bubbles lying on a branch to have the two marked points, contradicting the assumption that $p\neq q$, or to carry a marked point and two nodal points corresponding to $\Sigma_0$ and $\Sigma_1$, contradicting the assumption $h(z_1)\neq h(z_2)$ and $p\neq q$. Therefore, the only remaining case is when $\Sigma=\Sigma_0\cup\Sigma_1$ where $\deg(f|_{\Sigma_1})=2$. Observe that, since $f(z_1)=p\neq q=f(z_2)$ and $h(z_1)\neq h(z_2)$, it follows that exactly one of the marked points, say $z_1$, is on $\Sigma_1$ and $\Sigma_1$ cannot carry both marked points. Now let $\gamma\in \Aut(u)$ and recall that $\gamma$ fixes $\Sigma_0$ pointwise. Thus, the $(2:1)$-covering of $\Sigma_1$ defines an element of $\Aut(u)$ if and only if, both $z_1$ and the attaching node of $\Sigma_1$ to $\Sigma_0$, are ramification points. Therefore, we only have one possibility for each of the cases $z_1\in \Sigma_1$ or $z_2\in\Sigma_1$ so that $\Aut(u)\neq\Id$. This proves the first claim of the above statement and item $(1)$ of the second claim, as both of the above possibilities can be realized since $S\cong\P^1$.

    As for item $(2)$ of the second claim, let $[u=(h,f);z_1,z_2]$ be one of the two points of $\mathcal N_{p,q}$ that carry a non-trivial isotropy group $I:=\{\Id,\tau\}$. Recall that in the proof of Lemma \ref{orbibundleISOLemma}, we identified
    \[
    H^1(\Sigma;f^*\mathcal O_S(-1))\cong \C^2/(k\mapsto(k,k)).
    \]
    Under such identification and using the proof of Lemma \ref{orbibundleISOLemma}, we have that $\tau$ acts on $H^1(\Sigma,f^*\mathcal{O}_S(-1))$ by 
    \[
    [v_1,v_2]\mapsto[v_2,v_1]=-[v_1,v_2].
    \]
    On the other hand, let $(U,\tau)$ be an orbifold chart of $[u=(h,f);z_1,z_2]\in \mathcal N_{p,q}$ and consider a $\tau$-invariant metric on $U$. For $\epsilon>0$ small enough, the exponential map identifies an $\epsilon$-neighborhood of zero in $\tau$-fixed subspace $T_u\mathcal N_{p,q}^\tau$ with the fixed locus of $\tau$ in $U$. As $[u=(h,f);z_1,z_2]$ is an isolated point, it follows that $T_u\mathcal N_{p,q}^\tau=\{0\}$. On the other hand, as $\tau$ acts $\C$-linearly on $T_u\mathcal N_{p,q}$ and $\tau^2=\Id$, the result follows.
\end{proof}

\begin{theorem}\label{ThmII}
    The FOP Euler number of the derived orbifold chart $(\mathcal N_{p,q}, \mathrm{Ob}|_{\mathcal N_{p,q}},0)$ is $-1$. Therefore, 
    \[
        (ev_X)_*e^\text{FOP}(\mathcal{N},\mathrm{Ob}, 0)=-[S\times S]\in H_4(X\times X;\Z),
    \]
    where $e^\text{FOP}(\mathcal{N},\mathrm{Ob}, 0)$ denotes the FOP Euler class of the derived orbifold chart $(\mathcal{N},\mathrm{Ob}, 0)$.
\end{theorem}

\begin{proof}
    Denote by $x_1, x_2\in \mathcal N_{p,q}$ the two isolated points of $\mathcal N_{p,q}$ carrying non-trivial isotropy group and choose two disjoint trivializing neighborhoods $(U_{x_i}, \tau_i)$ for the obstruction bundle $\mathrm{Ob}|_{\mathcal N_{p,q}}\rightarrow \mathcal N_{p,q}$ around $x_i$, for $i=1,2$. Note that, from the proof of Proposition \ref{isotropyCLASSIFICATION}, we know that $T_{x_i}\mathcal N_{p,q}^{\tau_i}=\{0\}$ and $\mathrm{Ob}_{x_i}^{\tau_i}=\{0\}$ as both points $x_i$ are isolated and the action of $\tau_i$ on $\mathrm{Ob}_{x_i}$ has no fixed subspaces. Now using Proposition $4$ and Lemma $5$ of \cite{FukayaOno2001} or Lemma $5$ of \cite{BaiXuFOP}, we can find an orbibundle section $s_{x_i}:U_{x_i}\rightarrow \mathrm{Ob}|_{U_{x_i}}$ where it has the germ of a $\C$-polynomial map $P_i:T_{x_i}\mathcal N_{p,q}\cong \C^3\rightarrow \mathrm{Ob}_{x_i}\cong\C^3$ such that $P_i(-z)=-P_i(z)$ and $d_0P_i\in \mathrm{GL}_{3}(\C)$, for $i=1,2$. Now note that $\mathcal N_{p,q}\setminus(U_{x_1}\cup U_{x_2})$ is compact and for any $x\in \mathcal N_{p,q}\setminus(U_{x_1}\cup U_{x_2})$, the isotropy group $I_x$ of $x$ is trivial. Thus, noting that we are perturbing the zero section of $\mathrm{Ob}|_{\mathcal N_{p,q}}\rightarrow \mathcal N_{p,q}$, and using Lemma $2.51$ of \cite{BaiXuFOP}, Sard's Theorem and an equivariant partition of unity argument, we can find a globally smooth section $s:\mathcal N_{p,q}\rightarrow \mathrm{Ob}|_{\mathcal N_{p,q}}$ which is a transverse FOP section in the sense of \cite{BaiXuFOP} such that around each of $x_i$, $\{P_i,-P_i\}$ is a transverse multi-section.

    Noting that $\dim_\C \mathcal N_{p,q}=\mathrm{rank_\C}(\mathrm{Ob}|_{\mathcal N_{p,q}})$, we denote by $n\in\Q$ the weighted count of the zeros of $s$. By Proposition \ref{EulerNumProp}, we have that $n\equiv 0$. By equivariance of $P_i$, we have that $P_i(0)=0$ and hence $s(x_i)=0$ for $i=1,2$. On the other hand, as $d_0P_i\in \mathrm{GL}_{3}(\C)$, it follows that the sign contribution on each such zero of $s$ is $+1$. Thus, if we write $n=n_\text{manifold}+n_\text{orbifold}$ corresponding the zeros of $s$ with trivial and non-trivial isotropy respectively, it follows that $n_\text{orbifold}=\frac{1}{2}+\frac{1}{2}=1$ and thus, $n_\text{manifold}=-1$. This proves the first claim of the above statement.

    To show the second claim, we recall that $\mathcal N_{p,q}:=ev_S^{-1}(p,q)$ with $p\neq q\in S$ and using Lemma \ref{imageLemma}, we have $ev_X=(i\times i)\circ ev_S$. Moreover, we have shown that the evaluation map restricts to a submersion on $(S\times S)\setminus\Delta$. Let $y\in\mathcal N_{p,q}$ and consider a neighborhood of $y\in\mathcal N$. As $ev_S$ is a submersion, it follows that we have the following exact sequence:
    \[
    0\rightarrow T_y\mathcal N_{p,q}\rightarrow T_y\mathcal N\xrightarrow{d_y ev_S}T_{(p,q)}(S\times S)\rightarrow 0.
    \]
    From the exactness of the above sequence, it follows that 
    \[
    T_y\mathcal N/T_y\mathcal N_{p,q}\cong_{d_y ev_S} T_{(p,q)}(S\times S)
    \]
    and as for every $\gamma\in I_y$, $ev_S\circ \gamma=ev_S$, it follows by the extension property of FOP sections (c.f. Theorem 1.1 of \cite{BaiXuFOP}) that we can find an FOP section $s_{\mathcal N}:\mathcal N\rightarrow \mathrm{Ob}$ such that $s_{\mathcal N}|_{\mathcal N_{p,q}}\equiv s$. Now let $x\in\mathcal N_{p,q}$ such that $s_{\mathcal N}(x)=0$ and on a uniformizing chart we consider 
    \[
    d_xs_{\mathcal N}|_{\ker d_x ev_S}\equiv d_x s:T_x\mathcal N_{p,q}\rightarrow \mathrm{Ob}_x.
    \]
    As $\ker(d_x ev_S)= T_x \mathcal N_{p,q}$, it follows that, possibly after shrinking such a uniformizing neighborhood of $x\in\mathcal N$, say $U_x$, $ev_S$ is a local homeomorphism from $s^{-1}_{\mathcal N}(0)\cap U_x$ onto $S\times S$. On the other hand, if we also assume that such a neighborhood of $x$ is a trivializing neighborhood of $\mathrm{Ob}\rightarrow \mathcal N$, it follows by the inverse function theorem that if $y$ is another point on such neighborhood such that:
    \[
    s_{\mathcal N}(y)=0\text{ and } ev(y)=ev(x)
    \]
    then, $x=y$. This implies that the closure of the free-part of zero locus of $s_\mathcal N$ does not contain any of $x_1$ or $x_2$. Indeed, suppose that there exists a sequence $\{x_n\}_{n\geq 1}$ in $\mathcal N$ such that:
    \begin{enumerate}
        \item $s_\mathcal N(x_n)=0$, 
        \item $I_{x_n}=\Id$ for any $n\geq1$ and 
        \item $x_n$ converges to $x_1$ as $n\rightarrow\infty$.
    \end{enumerate}
    Now working on a uniformizing neighborhood $(U_{x_1},\tau_1)$ of $x_1\in \mathcal N$ and as $I_{x_n}=\Id$ for all $n\geq 1$, local injectivity of $ev_S$ provides us with the desired contradiction. Now the result follows after noting that $H_4(S\times S;\Z)$ is generated by $[S\times S]$ and $ev_X=(i\times i)\circ ev_S$.
\end{proof}

\begin{remark}
    It is important to note that, it is false in general that any smooth orbibundle section can be perturbed to a globally smooth transverse FOP section (c.f. \cite{BaiXuFOP}). Nevertheless, we can do so in the proof of Theorem \ref{ThmII} as we are working with the zero-section and since we only have two isolated points carrying non-trivial isotropy groups. For instance, we can take $P_i:T_{x_i}\mathcal N_{p,q}\cong\C^3\rightarrow \mathrm{Ob}_{x_i}\cong \C^3$ to be the identity mapping $z\in\C^3\mapsto z\in\C^3$.

    It is also important to note that, it is not obvious to us how to use a transverse FOP section to define a transverse multi-section, in general. In fact, in our case we can do so as $\Z/2$-equivariant complex polynomials are odd polynomials. On the other hand, near $(0,\Id)\in T_{x_i}\mathcal N_{p,q}\times \mathrm{Poly}(T_{x_i}\mathcal N_{p,q}, \mathrm{Ob}_{x_i})$ the universal zero locus, as in \cite{BaiXuFOP}, is $\{0\}\times\mathrm{Poly}(T_{x_i}\mathcal N_{p,q}, \mathrm{Ob}_{x_i})$ and hence, the graph $v\mapsto (v,\Id)$ is transverse to it.
\end{remark}

We finish this note with the following computation:

Let $F\in H_6(X;\Z)$ be the homology class of a fibre of $\pi_X:X\rightarrow\P(\mathcal O)$ and note that $F.[S]=1$. Theorem \ref{ThmII}, tells us that
\[
\langle S_{2[S]}F,F\rangle_\text{classical}=-1.
\]
Noting that, $\langle F,F\rangle_\text{classical}=0$ and using Theorem \ref{mainThmI}, it follows that,
\[
\langle F,F\rangle_\text{FOP}=-q^{2[S]}+\sum_{\omega(A)>0, A\neq 2[S]}q^A\langle S_AF,F\rangle_\text{classical}\neq 0=\langle F,F\rangle_\text{classical}.
\]

\nocite{BPX24,AMS21,AMSII,Pardon2022}

\bibliography{ref}
\bibliographystyle{alpha}

\bigskip
\noindent
Mohamad Rabah\\
Morningside Center of Mathematics,
Chinese Academy of Sciences.\\
\textit{E-mail address:} \texttt{mohamad@amss.ac.cn},
\texttt{mohammadbrabah@gmail.com}
\end{document}